\documentclass[11pt]{article}
\usepackage[letterpaper,hmargin=.75in,vmargin=.65in,footskip=24pt]{geometry}
\usepackage{amsmath,amssymb,amsthm}
\usepackage{microtype}
\usepackage[hidelinks]{hyperref}
\newtheorem{theorem}{Theorem}

\newtheorem{claim}{Claim}

\theoremstyle{definition}
\newtheorem{definition}{Definition}

\DeclareMathOperator{\inv}{inv}
\DeclareMathOperator{\maj}{maj}
\newcommand{\F}{\mathcal F}

\newcommand{\HH}{\mathcal H}

\hypersetup{pdftitle={The q,t-symmetry of Macdonald polynomials via a bijection on fillings}}
\begin{document}

\title{The $q,t$-symmetry of Macdonald polynomials via a bijection on fillings}
\author{Graham Hawkes}
\date{}

\maketitle

\begin{abstract}
We give a bijective proof of the $q,t$-symmetry of Macdonald polynomials using the fillings of Haglund--Haiman--Loehr~\cite{HHL}.
\end{abstract}

\setlength{\topsep}{5pt plus 2pt minus 1pt}
\setlength{\abovedisplayskip}{6pt plus 2pt minus 2pt}
\setlength{\belowdisplayskip}{\abovedisplayskip}

\section{Introduction}

We give a content-preserving bijection on fillings that preserves the entries and
interchanges $\inv$ and $\maj$ upon conjugating shape. Restricting to
unbarred entries this gives a bijective proof of
$\widetilde H_\mu(X;q,t)=\widetilde H_{\mu'}(X;t,q)$ by the
formula of Haglund--Haiman--Loehr~\cite[Theorem~2.2]{HHL}.
Following~\cite{HawkesDyck}, we use sequences of records called
archives. We apply the two involutions of~\cite{HHL} in opposite
roles on conjugate shapes to obtain the same archives for both shapes.
Nicholas Loehr independently addresses the symmetry bijectively
in~\cite{LoehrSymmetry}.

\begin{definition}
We use the convention that the diagram of a partition $\mu$ has its longest row at the bottom, and define the
\emph{reading order} to be left to right across rows from top to bottom.
We say two cells \emph{attack} if they lie in the same row, or
in consecutive rows with the upper cell strictly to the right of the lower.
For a cell $u$, write $a(u)$ for the number of cells in its row to its right
 and $l(u)$ for the number in its column above it.
\end{definition}

\begin{definition}
Fix a total order $<$ on the alphabet $\mathcal A=\{1,\bar 1,2,\bar 2,\ldots\}$.
We define the \emph{absolute value} of the letters $i$ and $\bar i$ to be $i$.
A \emph{filling} $w$ of $\mu$ assigns a letter $w(u)\in\mathcal A$ to
each cell $u$. The \emph{content} of a filling is its multiset of entries.
Define the \emph{standardization} of $w$ to be the total
order $\succ$ on its cells determined by the following rule.
For distinct cells $u,v$ listed in reading order, $u\succ v$ precisely
when $w(u)>w(v)$ or when $w(u)=w(v)$ and their common entry is barred.

Define a \emph{descent} of $w$ to be a cell $u$ with a cell $v$
immediately below it such that $u\succ v$. Listing each attacking
pair $(u,v)$ in reading order, define
\begin{align*}
 \inv(w)&=\#\{\text{attacking pairs }(u,v):u\succ v\}
                   -\sum_{u\text{ a descent}}a(u),\\
 \maj(w)&=\sum_{u\text{ a descent}}\bigl(l(u)+1\bigr).
\end{align*}
\end{definition}

\begin{theorem}\label{th:main}
Fix any total order on $\mathcal A=\{1,\bar 1,2,\bar 2,\ldots\}$.
For each $n\ge 0$ there is a bijection on fillings of partitions of $n$
with entries in $\mathcal A$ that sends each shape $\mu$ to its transpose
$\mu'$, preserves content, and interchanges $\inv$ and $\maj$.
\end{theorem}

\section{Proof}

\begin{claim}\label{cl:mixed}
Fix a shape $\mu$ and an order on $\mathcal{A}$. Suppose $a<\bar b$ with no letters in between in this order. There is an involution $\alpha$ between
fillings in this order and fillings with the order of these letters swapped
that preserves content, $\inv$ and $\maj$.
\end{claim}

\begin{proof}
Let $T$ denote the cells containing $a$ or $\bar b$.  Divide $T$ into maximal vertical
connected blocks. Color the top edge of each block red and the bottom edge blue.
Now pair the blue bottoms of blocks with the red tops of blocks in the following way. 
Starting at a blue bottom, initialize a count to $0$.   Read along the horizontal lines of the diagram moving in reading word
order, and, on reaching the bottom right corner return to the top left corner and continue.  Each time you read a blue bottom increase the count by $1$ and each time you read a red top decrease by $1$.  When the count first returns to $0$, pair the starting blue bottom with that red top.   

Suppose you start with the order $a<\bar b$.
Now start on any block and move all entries down one square, moving the entry that has crossed over a blue bottom under the red top paired to that bottom and move the entries in the new block down, continuing until a cycle is complete. Continue until all blocks have been processed.  

Now, since $a$ and $\bar b$ are adjacent in the alphabet we need only monitor statistic contributions coming from pairs internal to $T$. 
First, note that after the map is applied and the order is switched to  $\bar b<a$ the descent set is preserved.  Indeed, among descents internal to $T$, before the alphabet modification exactly cells containing a $\bar{b}$ that are not the lowest box in their block are descents, and, after it, exactly cells above a cell with a $\bar{b}$ are descents. 

Before the steps are applied, think of each $\bar{b}$ as owning the attacking pairs (inside of $T$) involving it as the first element in the pair.   Afterwards think of it as owning the attacking pairs (inside of $T$) that involve it as the second element in the pair.  We will show that for each $\bar{b}$ that is moved, it owns the same number of attacking pairs before and after the map. Suppose some $\bar{b}$ starts in cell $u$.  Put your finger in the box directly below $u$.  It has the same number of earlier attacking cells as $u$ has later attacking cells.  Thus if this lies in $T$ we are done.  

Otherwise, if the destination box lies past your location in reading order move your finger in reading word order pausing only at each cell you enter that has a blue line or a red line directly above it until you get to the destination box $v$. Each time you pause at a box that has a blue line as its top you lose one earlier attacking cell.  Each time you pause at a box after previously visiting a red cell you gain one attacking cell (in some cases simultaneously gaining and losing). The pairing of blue and red lines ensures when you enter the destination these numbers of gains and losses are equal. 

If the destination box lies earlier in the reading word move in reverse reading order towards it again pausing at the same locations. Now each time entering a cell after visiting a cell with a blue line over it you gain an attacking cell and each time you enter a cell with a red line over it you lose one.  Since there are equally many red and blue lines overall, the matching ensures as you move in the reverse direction you also gain and lose an equal number of attacking cells. 

Since the descent set also agrees, the arm correction in
$\inv$ is unchanged.  Thus $\inv$ and $\maj$ are preserved. If $\bar b<a$ apply the inverse construction.
\end{proof}

\begin{definition}
For a filling $w$, let $p(w)$ be its number of unbarred entries and $b(w)$
its number of barred entries. Define the \emph{sign} of $w$ to be $(-1)^{b(w)}$. If $b(w)=0$ we say the content is \emph{ordinary}.
\end{definition}

\begin{claim}\label{cl:bar-switch}
Fix a shape $\mu$ and order on $\mathcal{A}$. Suppose $a$ and $\bar b$ are adjacent in the alphabet. On fillings containing $a$ or $\bar b$
there is a sign-changing involution preserving standardization, denoted
by $\beta$ for $a<\bar b$ and by $\beta'$ for $\bar b<a$.
\end{claim}
\begin{proof}
To define $\beta$ (resp. $\beta'$) find the last (resp. first) $a$ or $\bar{b}$ in reading word order and change it to the other of the two letters.  This preserves standardization and hence $\inv$ and $\maj$. 
\end{proof}

\begin{claim}\label{cl:ordinary}
Fix a shape $\mu$ and order on $\mathcal{A}$.  If $a<b$ are adjacent unbarred letters in this order,
there is a bijection $\gamma$ from fillings of $\mu$ using this order to fillings of $\mu$ using the same order but with $b<a$ that preserves content, $\inv$ and $\maj$.  
\end{claim}

\begin{proof}
It suffices to show that for any subset of cells $T$ and any $r,s$ with $r+s=|T|$ there is a bijection from fillings of $T$ with the order $a<b$ and content $(r,s)$ to those with content $(s,r)$ that preserves $\inv$ and $\maj$.  Let $c$ be an unbarred letter and $\bar{d}$ a barred letter.
Using the order $c<\bar d<a<b$ let $F(i,j,k,\ell)$ denote the set of fillings of $T$ with content $(i,j,k,\ell)$.  
Using the order $c<a<\bar d<b$ let $G(i,j,k,\ell)$ denote the set of fillings of $T$ with content $(i,j,k,\ell)$.  
Set
\[
\mathcal F=\bigcup_{p,q,t}F(p,q,r,t),
\qquad
\mathcal G=\bigcup_{p,q,t}G(p,r,q,t),
\]
where both unions range over $p,q,t\ge0$ with $p+q+t=s$ and $q$ even.
Applying $\alpha$ to the middle two letters gives an $\inv$ and $\maj$ preserving bijection
$\mathcal F\to\mathcal G$. On the other hand,  $\beta'\circ\alpha\circ\beta$ gives an $\inv$ and $\maj$ preserving bijection from $\mathcal F \setminus F(0,0,r,s)$ to  $\mathcal G \setminus G(s,r,0,0)$ where $\beta$ acts on the first two letters and $\beta'$ acts on the last two letters.  Canceling the second bijection against the first using Garsia-Milne gives the needed bijection.  
\end{proof}
\begin{claim}\label{cl:orders}
Fix a shape $\mu$ and two total orders on $\mathcal A$. There is a
bijection $\phi$ between fillings of $\mu$ in the two orders that preserves
content, $\inv$ and $\maj$.
In a fixed alphabet order, any two ordinary (resp.\ all-barred) contents
whose multiplicities sort to the same partition admit a bijection between
their fillings of $\mu$ that preserves $\inv$ and $\maj$.
\end{claim}
\begin{proof}
We describe the bijection for each fixed content. Use insertion sort to decompose the permutation needed to pass from (the relevant finite parts of) one alphabet to the other into adjacent transpositions.  It remains to show there is a bijection
between any fillings for any two orders that differ by a single transposition. Unless the two letters involved are both barred, Claims~\ref{cl:mixed} and~\ref{cl:ordinary} provide the needed bijections. 
In order to change the order of letters $\bar a<\bar b$, reverse the
alphabet order and switch the barred/unbarred status of every letter (this reverses the standardization of each filling), then apply $\gamma$ to switch the order of the letters $b<a$ to $a<b$, and finally reverse the whole alphabet again and switch the barred/unbarred status of each letter.  

Let $N_{\mu, \inv}$ denote the sum over all cells $u$ of the number of later attacking cells, minus $a(u)$ if $u$ is not in the bottom row.   Let $N_{\mu, \maj}$ denote the sum over all cells $u$ of $l(u)+1$ if $u$ is not in the bottom row.   The three steps of the construction above send $(\inv, \maj)\rightarrow (N_{\mu, \inv}-\inv, N_{\mu, \maj}-\maj) \rightarrow (N_{\mu, \inv}-\inv, N_{\mu, \maj}-\maj) \rightarrow (\inv,\maj)$. The second assertion follows from the first after relabeling the alphabet. 
\end{proof}

\begin{definition}
Let $w$ be an ordinary filling and suppose that sorting its content gives the partition $\upsilon$.
The  \emph{partition-content representative} of $w$ is its image under
the bijection of the second assertion to ordinary fillings of content $\upsilon$.
\end{definition}

\begin{definition}
Define the \emph{absolute content} of a filling $w$ to be the
sequence whose $i$th entry counts the number of entries of absolute value $i$ in  $w$. Write $\rho\le\eta$ when each initial sum of $\rho$
is at most that of $\eta$.
\end{definition}

\begin{claim}[{Haglund--Haiman--Loehr~\cite[Lemma 5.2]{HHL}}]\label{cl:flip-b}
Fix a total order on $\mathcal A$, a shape $\mu$, and an absolute content
$\rho$ of size $|\mu|$.
If $\rho\nleq\mu$, the fillings of shape $\mu$ and absolute content
$\rho$ admit an involution $\iota$ that preserves $\inv$ and changes
$b(w)$ and $\maj(w)$ by the same amount, either $+1$ or $-1$.
\end{claim}
\begin{proof}
By Claim~\ref{cl:orders}, it suffices to use the order
$1<2<3<\cdots<\bar3<\bar2<\bar1$.
Since $\rho\nleq\mu$ there is some minimal $a$ such that 
an entry of absolute value $a$ lies above row $a$.
Switch the barred status of its first occurrence in
reading order.  Of the cell containing this $\bar{a}$ or $a$ and that above it (if it exists) exactly one forms a descent, depending on whether the $a$ is barred or unbarred respectively, verifying the $\maj$ change (if the cell has no cell above it $\bar{a}$ contributes 1 to $\maj$ and $a$ contributes 0).  In either case the number of decreasing attacking pairs involving the cell containing the $\bar{a}$ or $a$ minus the arm correction due to the descent is equal to the number of boxes to the left of the cell.  
\end{proof}

\begin{claim}[{Haglund--Haiman--Loehr~\cite[Section 5.1]{HHL}}]\label{cl:flip-a}
Fix a total order on $\mathcal A$, a shape $\mu$, and an absolute content
$\rho$ of size $|\mu|$.
If $\rho\nleq\mu'$, the fillings of shape $\mu$ and absolute content
$\rho$ admit an involution $\iota^*$ that preserves $\maj$ and changes
$b(w)$ and $\inv(w)$ by the same amount, either $+1$ or $-1$.
\end{claim}
\begin{proof}
By Claim~\ref{cl:orders}, it suffices to use the order
$1<\bar1<2<\bar2<\cdots$.
Since $\rho\nleq\mu'$ the pigeonhole principle ensures some 
absolute value occurs twice in one row and hence two attacking cells share an absolute value.
Take the smallest absolute value shared by attacking cells. Among its
attacking pairs $(u,v)$ in reading order, choose $v$ as late as possible,
then $u$ as late as possible, and switch the barred status of $u$.
Altering the barred status of $u$ does not change the descent set and alters whether the attacking pair $(u,v)$ is decreasing but not whether any other attacking pair is. 
\end{proof}

\begin{definition}\label{def:expansion}
Fix a total order on $\mathcal A$ and a content $\nu$.
A \emph{subscripted filling} of content $\nu$ is a filling that uses
ordinary letters and subscripted versions of them. 
Each $a$ appears as many times as dictated by the content $\nu$
and the total number of all subscripted $a$'s is equal to the number 
of $\bar{a}$'s that is prescribed by $\nu$.  For each $a$ with at least
one subscripted entry, all subscripts
$\{1,\ldots,k_a\}$  must appear for some $k_a\ge 1$.  The standardization 
of a subscripted filling is that given by replacing each
$\bar{a}$ in the alphabet by $a_1<\cdots<a_{k_a}$ and considering the later in reading word order
 of
equal subscripted entries greater. 
Define the \emph{sign} of a subscripted filling
to be $(-1)^k$, where $k$ is the number of distinct subscripted
letters in the filling.
\end{definition}

\begin{definition}
Let $X$ and $Y$ be sets equipped with sign, $\inv$, and $\maj$.  Define a \emph{signed enlargement} from $X$ to $Y$ to be an embedding
preserving sign, $\inv$ and $\maj$, together with a sign-changing
involution on the complement of its image that preserves $\inv$ and $\maj$.
\end{definition}

\begin{claim}\label{cl:cuts}
Fix a shape $\mu$, a total order on $\mathcal A$ and a content $\nu$.
There is a signed enlargement $\zeta$ from fillings of $\mu$ of
content $\nu$ to subscripted fillings of $\mu$ of content $\nu$.
 $\zeta(w)$ is defined by, for each $\bar a$ occurring $m$ times in $w$, replacing its occurrences
in reverse reading order by $a_1,\ldots,a_m$.
\end{claim}

\begin{proof}
It is clear that $\zeta$ is an injection and preserves sign and 
standardization and thus $\maj$ and $\inv$.  

Given a subscripted filling outside the image of $\zeta$, take the
least positive integer $a$ for which the subscripts on the subscripted $a$'s
do not strictly decrease in reading order. Trace your finger over the subscripted letters in order of increasing subscripts, moving in reading word order among equal subscripts. The first time your finger moves in forward reading word order, stop.  If the current subscript is greater than the previously visited one, lower the current subscript and all unvisited subscripts by one.  Otherwise, raise the current subscript and all unvisited ones by one. 

The fact the filling lies outside the image of $\zeta$ implies this is always possible.  It is clearly an 
involution and preserves the standardization and thus $\maj$ and $\inv$.  Since the total number of
distinct subscripts changes by one it inverts sign. 
\end{proof}

\begin{definition}
A \emph{note} is a sequence of integers $(p,b_1,\ldots,b_k)$
with $p\ge0$ and each $b_j>0$. 
If $L$ is a list of notes we define the content of $L$
to have value at $i$ equal to the initial entry of 
the $i^{th}$ note in $L$ and have value at $\bar{i}$ equal to the
sum of the non-initial entries of the $i^{th}$ note. 
Write $p(L)$ for the sum of the initial entries and $b(L)$ for the
sum of the non-initial entries.  Define $k(L)$ to be the total number of
 non-initial
entries in $L$  and the sign of $L$ to be $(-1)^{k(L)}$. 
Define $\rho(L)$ to be the sequence of sums of the entries of each note and $\upsilon(L)$ to be the partition obtained by sorting the 
non-zero entries across all notes decreasingly.
\end{definition}

\begin{claim}\label{cl:lists}
Fix a shape $\mu$, a total order on $\mathcal A$ and a content
$\nu$. There is a signed enlargement
from fillings $w$ of $\mu$ of content $\nu$ to pairs $(L,F)$ where
$L$ is a list of notes with content $\nu$ and $F$ is an ordinary
filling of $\mu$ of content $\upsilon(L)$,
where the sign of $(L,F)$ is taken to be that of $L$ and the $\inv$ and $\maj$ are taken to
be that of $F$.
\end{claim}
\begin{proof}
By Claim~\ref{cl:cuts} there is a signed enlargement from fillings of $\mu$ of
content $\nu$ to subscripted fillings of $\mu$ of content $\nu$.
There is a sign, and statistic preserving bijection from the latter set
to the set of pairs $(L,F)$ in the claim given by recording the content as a
list of notes $L$ and by considering the subscripted filling an ordinary 
filling and then replacing it by its partition-content representative. 
\end{proof}

\begin{definition}
Let $X,Y$ be sets equipped with a sign and a pair of statistics.
 A \emph{signed matching}
$X\simeq Y$ is a bijection $X^+\sqcup Y^-\longrightarrow X^-\sqcup Y^+$
preserving both statistics. We say $X$ \emph{cancels} if $X\simeq\varnothing$.
The sign of a Cartesian product of such sets is the product of their signs and
its statistics are given by the coordinate-wise sum of their statistics. 
\end{definition}

\begin{definition}
For partitions $\mu$ and $\lambda$ of the same size, let $\F_\mu(\lambda)$
denote the set of ordinary fillings of shape $\mu$ with $\lambda_i$ copies
of $i$ for each $i$.
\end{definition}

\noindent\textit{Until Definition~\ref{def:archive}, fix partitions $\lambda$
and $\mu$ of $n>0$ and call $\mu$ the \emph{target}.}

\begin{definition}
Suppose $\lambda\nleq\mu$. An \emph{above-target record} $r$ at
$\lambda$ is a list $L$ of $\ell(\lambda)$ notes with $\rho(L)=\lambda$.
Define the \emph{identity record} to be $((\lambda_1),\ldots,(\lambda_{\ell(\lambda)}))$.
Define the output of $r$ as $\theta(r)=\upsilon(L)$, its cost to be $b(L)$, its sign
to be $(-1)^{k(L)}$ and its statistics to be $(0,-b(L))$.
\end{definition}

\begin{claim}\label{cl:local-away}
Suppose $\lambda\nleq\mu$ and let $\mathcal R_{\uparrow}(\lambda)$
be the set of above-target records at $\lambda$. We have signed matchings
\begin{equation}\label{eq:local-away}
 \bigsqcup_{r\in\mathcal R_{\uparrow}(\lambda)}
    \{r\}\times\F_\mu(\theta(r))\simeq\varnothing,
 \qquad
 \bigsqcup_{r\in\mathcal R_{\uparrow}(\lambda)}
    \{r\}\times\F_{\mu'}(\theta(r))\simeq\varnothing,
\end{equation}
where the statistics of a filling $F$ are taken to be
$(\inv(F),\maj(F))$ and $(\maj(F),\inv(F))$, respectively.
The identity record has positive sign, cost zero and output $\lambda$.
Every other record has positive cost.
\end{claim}
\begin{proof}
Take all fillings $w$ of $\mu$ (resp.\ $\mu'$) of absolute content
$\lambda$ with statistics $(\inv(w),\maj(w)-b(w))$
(resp.\ $(\maj(w),\inv(w)-b(w))$). By Claim~\ref{cl:lists} there is
a signed enlargement from these fillings to the corresponding pairs
in~\eqref{eq:local-away}, since for each fixed content we subtract
the same number, $b(w)=b(L)$, from the second statistic on both objects.
Thus it suffices to show the former sets cancel.  But since $\lambda\nleq\mu$, Claim~\ref{cl:flip-b} (resp.\ Claim~\ref{cl:flip-a})
gives a sign-inverting involution $\iota$ (resp.\ $\iota^*$) on these
fillings preserving both statistics.

The last two statements are clear. 
\end{proof}

\begin{definition}\label{def:boundary-record}
Suppose $\lambda<\mu$. Number the boundary steps of $\lambda$
from northwest to southeast, starting at $1$. Let $x_j$ be the
position of the $j^{th}$ horizontal step.
Define a \emph{below-target pseudo-record} $r$ at $\lambda$ to be a permutation
$\pi$ of $1,\ldots,\lambda_1$ and nonempty sets of integers
$S_1,\ldots,S_{\lambda_1}$ satisfying
$x_j\le\min S_j\le\max S_j=\ell(\lambda)+\pi(j)$.
A \emph{below-target record} is a below-target pseudo-record with all $S_j$ disjoint.

Define the \emph{identity record} to be $(\pi,S)$ as follows. Start each $S_j$ with $x_j$.
While its largest element $i$ is not greater than $\ell(\lambda)$,
append the position of the $i$th downward step. 
Take $\pi(j)=\max S_j-\ell(\lambda)$.

Define the list, $L$, of notes corresponding to  a pseudo-record to be the 
list whose $j$th note is obtained by taking successive
differences in the concatenated list $\{x_j\}:S_j$ (listing the elements of $S_j$ in increasing order). 
Define the output of $r$ to be $\theta(r)=\upsilon(L)$, its cost $p(L)$, its sign
$(-1)^{n+k(L)}\operatorname{sgn}(\pi)$ and its statistics $(p(L),0)$.
\end{definition}

\begin{claim}\label{cl:local-column}
Suppose $\lambda<\mu$ and let $\mathcal R_{\downarrow}(\lambda)$
be the set of below-target records at $\lambda$. We have signed matchings
\begin{equation}\label{eq:local-column}
 \bigsqcup_{r\in\mathcal R_{\downarrow}(\lambda)}
    \{r\}\times\F_\mu(\theta(r))\simeq\varnothing,
 \qquad
 \bigsqcup_{r\in\mathcal R_{\downarrow}(\lambda)}
    \{r\}\times\F_{\mu'}(\theta(r))\simeq\varnothing,
\end{equation}
where the statistics of a filling $F$ are taken to be
$(\inv(F),\maj(F))$ and $(\maj(F),\inv(F))$, respectively.
The identity record is in fact a record, has
 output $\lambda$, cost zero and positive sign. Every other record of cost zero has output
strictly dominating $\lambda$.
\end{claim}

\begin{proof}
Let $\widehat{\mathcal R}_{\downarrow}(\lambda)$ denote the set of
below-target pseudo-records at $\lambda$. We first give a signed
enlargement of each of the two left-hand sides of~\eqref{eq:local-column}
to the corresponding set with $\mathcal R_{\downarrow}(\lambda)$
replaced by $\widehat{\mathcal R}_{\downarrow}(\lambda)$.
The injection is the identity.  Given a pair $(r,F)$ outside the image, let $t$ be the smallest
integer appearing in more than one of the sets $S_j$ and let $i<j$
be the two smallest indices of sets containing $t$. Interchange the
portions of $S_i$ and $S_j$ following $t$ and interchange $\pi(i)$
and $\pi(j)$, leaving $F$ fixed~\cite{GV}. Since $\upsilon(L)$ is unchanged, $F$ still has
the required content. This is clearly an involution, since $p(L)$ is unchanged it
preserves both statistics, and since $k(L)$ is preserved and the permutation switches sign, it reverses the sign.
Thus it suffices to show ~\eqref{eq:local-column} with   ${\mathcal R}_{\downarrow}(\lambda)$ replaced by $\widehat{\mathcal R}_{\downarrow}(\lambda)$.

Now fix a permutation $\pi$. Set $\tau_j=\lambda'_j-j+\pi(j)$
for $1\le j\le\lambda_1$. Since $x_j=\ell(\lambda)-\lambda'_j+j$,
the lists of notes corresponding to the pseudo-records are precisely
those satisfying $\rho(L)=\tau$.
Thus the pairs $(r,F)$ are just the pairs $(L,F)$
of Claim~\ref{cl:lists} with $\rho(L)=\tau$.
Applying Claim~\ref{cl:lists} for each fixed content gives a signed
enlargement from fillings $w$ of $\mu$ (resp.\ $\mu'$) of absolute
content $\rho$ (with $p(w)$ added to the first statistic and sign multiplied by $(-1)^n \operatorname{sgn}(\pi)$) to these pairs.

It remains to show that the fillings $w$ of $\mu$ (resp.\ $\mu'$)
of absolute content $\rho$ with statistics
$(\inv(w)+p(w),\maj(w))$ (resp.\ $(\maj(w)+p(w),\inv(w))$) cancel.
Now $\sum_{j\le s}\pi(j)\ge 1+\cdots+s$ implies $\tau\ge\lambda'$,
and $\lambda<\mu$ implies $\lambda'>\mu'$ so certainly $\tau\nleq\mu'$.
Thus we may apply the sign-inverting involution $\iota^*$
of Claim~\ref{cl:flip-a} (resp.  $\iota$ of Claim~\ref{cl:flip-b}).
Since $\iota^*$ (resp. $\iota$) preserves $\maj$ (resp. $\inv$) and changes $p(w)=n-b(w)$ the opposite amount
it changes $\inv$ (resp. $\maj$) the statistics are preserved.   
This proves~\eqref{eq:local-column}.

Next, we prove the statements about the identity record.
First, note that for the identity record, the $S_j$ are indeed pairwise disjoint:
If $t$ appears in both $S_i$ and $S_j$ for $i \neq j$ then all of the elements at most $t$ appearing in
$S_i$ and $S_j$ are the same which would imply $x_i=x_j$ which is absurd. 
Since the maximum of each $S_j$ is a number between $\ell(\lambda)+1$ and $\ell(\lambda)+\lambda_1$ inclusive
this implies that each such number appears exactly once as a maximum of an $S_j$. Thus the identity is a record. 
Now, by construction each successive difference in each $S_j$, say $t_{j,c+1}-t_{j,c}$ is equal to the part of $\lambda$  whose corresponding downward step is labeled by $t_{j,c}$. Thus each successive difference counts a different part of $\lambda$ and the sum of these differences is $n$ so each part is counted once. Thus the output of the identity is $\lambda$.    

To compute the sign of the identity record write out the numbers $1,2,\ldots,\ell(\lambda)+\lambda_1$ (corresponding to the boundary steps of $\lambda$) and then put a prime on each number corresponding to a down step.  For each $j$ consider the subset of this list corresponding 
to the elements of $S_j$ and cycle these entries left among themselves, moving the first (the unprimed) entry in this subset to the last position.  For each $j$ this changes the sign of the list (considered as a permutation) by a factor of $(-1)^{|S_j|-1}$ so the final sign of the permutation is $(-1)^{k(L)}$.  On the other hand, the unprimed entries have been permuted amongst themselves by $\pi^{-1}$ while after the operation is complete all primed entries precede all unprimed entries, so each primed entry has moved past as many unprimed entries as the length of the row it originally labeled.  Since, in addition the order of the primed entries among themselves does not change, the sign of the permutation is $\operatorname{sgn}(\pi)(-1)^{|\lambda|}$.  Equating these two signs shows the identity has positive sign.

Next suppose a record has cost $0$ and output $\lambda$ but is not the identity. Consider the largest $i$ such that the position of the $i^{th}$ downward step is not preceded by $i$ in the $S_j$ in which it lies.  By the choice of $i$ the $i^{th}$ downward step's position must exist in some $S_j$ and be preceded by something smaller than $i$.  
Thus there are $\ell(\lambda)+1-i$ parts in the record's output that sum to more than the sum of the largest  $\ell(\lambda)+1-i$ parts of $\lambda$. 
Finally suppose a non-identity cost $0$ record has an output that does not dominate $\lambda$. Consider the smallest $h$ such that the largest $h$ parts of the output sum to less than $\lambda_1+\cdots + \lambda_h$. 
Consider the position numbers  \(d_{\ell(\lambda)-h+1},\ldots,d_{\ell(\lambda)}\) of the last \(h\) downward steps (numbering boundary steps NW to SE). For each such position \(d_i\), let \(t_i\) be the element preceding it in the \(S_j\) in which it lies, or take \(t_i=d_i\) if \(d_i\) does not appear in any \(S_j\). By the properties of a record the  \(t_i\) are all distinct and at most $\ell(\lambda)$ since none is equal to the maximum of an $S_j$. Thus the sum of the $t_i$ is at most 
$
 \sum_{i=\ell(\lambda)-h+1}^{\ell(\lambda)}(i).
$
But each \(d_i-t_i\) is either zero or a part of the record's output. Hence the sum of the largest \(h\) parts of the output is at least
\[
\begin{aligned}
\sum_{i=\ell(\lambda)-h+1}^{\ell(\lambda)}(d_i-t_i)
&\geq \sum_{i=\ell(\lambda)-h+1}^{\ell(\lambda)}(d_i-i)
=\sum_{i=1}^{h}\lambda_i,
\end{aligned}
\]
which is a contradiction.
\end{proof}

\begin{definition}\label{def:target-record}
Suppose $\lambda=\mu$. For a sequence $\tau$
of $\ell(\lambda)$ nonnegative integers write $
N(\tau)=\sum_{s=1}^{\ell(\lambda)-1}
\sum_{i=s+1}^{\ell(\lambda)}\tau_i
$.
An \emph{on-target pseudo-record} $r$ at $\lambda$ is a list
$L$ of $\ell(\lambda)$ notes of total sum $n$ with the last
note consisting of a single entry.
An \emph{on-target record} is an on-target pseudo-record
satisfying $\rho(L)\le\lambda$.  The \emph{identity record} is $((\lambda_1),\ldots,(\lambda_{\ell(\lambda)}))$.
Given a pseudo-record $r$, define the output $\theta(r)=\upsilon(L)$, cost
$c=N(\rho(L))-N(\lambda)+b(L)$, sign $(-1)^{k(L)}$ and statistics $(0,-c)$.
\end{definition}

\begin{claim}\label{cl:local-target}
Suppose $\lambda=\mu$ and let $\mathcal R_{=}(\lambda)$ be the set of on-target records at $\lambda$.
We have signed matchings
\begin{equation}\label{eq:local-target}
 \bigsqcup_{r\in\mathcal R_{=}(\lambda)}
    \{r\}\times\F_\mu(\theta(r))\simeq\{\ast\},
 \qquad
 \bigsqcup_{r\in\mathcal R_{=}(\lambda)}
    \{r\}\times\F_{\mu'}(\theta(r))\simeq\{\ast\},
\end{equation}
where the statistics of a filling $F$ are taken to be
$(\inv(F),\maj(F))$ and $(\maj(F),\inv(F))$, respectively, and where, 
 $\ast$ is defined to be an element having positive sign and statistics
$(0,N(\lambda))$.
The identity record has output $\lambda$, cost $0$ and positive sign.
Every other record has positive cost.
\end{claim}
\begin{proof}
 We claim there is a signed enlargement
of each left-hand side of~\eqref{eq:local-target} to the corresponding sets
with $ \mathcal R_{=}(\lambda)$ replaced by $\widehat{\mathcal R}_{=}(\lambda)$ 
where the latter denotes the set of on-target 
pseudo-records at $\lambda$.
Take the injection of this enlargement to be the identity, so it remains to 
find a sign changing involution on the pairs $(L,F)$ 
with $\rho(L)\nleq\lambda$.
But for each $\tau\nleq\lambda$, Claim~\ref{cl:lists} implies there is a signed enlargement
to such pairs with absolute content $\tau$ from 
fillings $w$ of
$\mu$ (resp.\ $\mu'$) of absolute content $\tau$ containing no
$\overline{\ell(\lambda)}$ and equipped with statistics
$(\inv(w),\maj(w)-b(w)+N(\lambda)-N(\tau))$
(resp.\ $(\maj(w),\inv(w)-b(w)+N(\lambda)-N(\tau))$).
It therefore suffices to cancel these fillings.
Since $\lambda=\mu$ and $\tau\nleq\lambda$, the involution
$\iota$ of Claim~\ref{cl:flip-b}
(resp.\ $\iota^*$ of Claim~\ref{cl:flip-a})
reverses sign and preserves the assigned statistics.
We need only check that it does not introduce
a $\overline{\ell(\lambda)}$.
To see this, choose some $s<\ell(\lambda)$ such that
$
\sum_{i=1}^s\tau_i>\sum_{i=1}^s\lambda_i.$
This   forces an entry of absolute value at most $s$
above the bottom $s$ rows (resp., forces a repeated
absolute value at most $s$ in some row of $\mu'$).
Thus the $\iota$ (resp., $\iota^*$) acts on an absolute
value at most $s$.

We now give a signed enlargement from $\{\ast\}$ to each
left-hand side of~\eqref{eq:local-target} with
$\mathcal R_{=}(\lambda)$ replaced by
$\widehat{\mathcal R}_{=}(\lambda)$.
Take the injection to send $\ast$ to the pair $(L,F)$ where
$L=((n),(0),\ldots,(0))$ (and $F$ has all entries $1$). Given 
any other pair, choose the least $i < \ell(\lambda)$
such that the sum of the non-initial entries of note $i$ and the initial entry 
of note $i+1$ is not $0$.  If the initial entry of note $i+1$ is positive, move it 
to the end of note $i$ and replace it with $0$.  Otherwise take the last entry of 
note $i$, remove it, and replace the initial $0$ in note $i+1$ with that value. Keep $F$ fixed.
It is clear this is a well-defined sign changing involution that fixes the first statistic. 
By the definition of $N(\tau)$ it preserves the second statistic as well. This
proves~\eqref{eq:local-target}.

The statement about the identity record is clear.  
For a non-identity record, since $\rho(L)\le\lambda$ and both sequences
sum to $n$ it follows that $ \sum_{i=s+1}^{\ell(\lambda)}(\rho(L)_i-\lambda_i)$ is
non-negative for each  $1 \le s < \ell(\lambda)$. Thus $N(\rho(L)) - N(\lambda)$ is non-negative and $0$ only when $\rho(L)=\lambda$.  Since $b(L) \ge 0$,
the cost is $0$ only  when  $\rho(L)=\lambda$  and $b(L)=0$ which would imply the record is the identity. 

\end{proof}

\begin{claim}\label{cl:bounds}
Let $F\in\F_\mu(\eta)$ (resp.\ $\F_{\mu'}(\eta)$)
with statistics $(a,b)=(\inv(F),\maj(F))$
(resp.\ $(a,b)=(\maj(F),\inv(F))$). Then
\[
0\le a\le N(\mu'),\qquad 0\le b\le N(\mu).
\]
In either case, when $\eta=\mu$, there is exactly
one filling with statistics $(0,N(\mu))$.
\end{claim}

\begin{proof}
Suppose there is a
filling in  $\F_\mu(\eta)$ (resp.\ $\F_{\mu'}(\eta)$)  with $a<0$ or $b>N(\mu)$. Among all such fillings, choose a filling $F$
maximizing  $b-a$ and then having content $\eta$
maximal in dominance order.
Restrict the corresponding matching of
Claims~\ref{cl:local-away}--\ref{cl:local-target}
at $\eta$ to statistics $(a,b)$.
Since $(a,b)\ne(0,N(\mu))$, the right-hand side is empty.
The left-hand side contains the pair $(r_{\rm id},F)$ which
has positive sign so it must also contain a negative pair
$(r,F')$ where $r$ is not the identity.

Let $c$ be the cost of $r$ and $(a',b')$ the statistics of
$F'$ and first suppose $c>0$.  Then either $(a'+c,b')=(a,b)$ or else $(a',b'-c)=(a,b)$. In either
case $b'-a'$ exceeds $b-a$ a contradiction.  Second, if $c=0$ then $r$ is a cost $0$ non-identity record,
which implies by Claim~\ref{cl:local-column} that the content
$\theta(r)$ of $F'$ strictly dominates $\eta$. Since
$(a',b')=(a,b)$, this contradicts maximality of $\eta$.
Applying these results to the partition $\omega=\mu'$ implies there is no filling with $a>N(\mu')$ nor with $b<0$.

Finally, restrict the corresponding matching of
Claim~\ref{cl:local-target} to statistics $(0,N(\mu))$.
On the left-hand side, a nonidentity record must have positive cost $c>0$ so any pair  having second statistic $N(\mu)$ involving it
 must involve a filling with second statistic $N(\mu)+c$, which we have just
shown is impossible. Hence only the identity record
contributes on the left, giving a bijection between
fillings of content $\mu$ with statistics $(0,N(\mu))$
and $\{\ast\}$.
\end{proof}

\begin{definition}\label{def:archive}
Fix the target $\mu$.
A \emph{partial archive} at $\lambda$
is a list $(r_1,\ldots,r_j)$ for which there are partitions
$\lambda=\lambda^0,\lambda^1,\ldots,\lambda^j$ such that
each $r_i$ is a non-identity record at $\lambda^{i-1}$
with output $\lambda^i$. The statistics of a partial archive are the sum of
the statistics of its records and its sign is $(-1)^j$ times the product of the signs of
its records.
A (complete) archive is a partial archive such that $\lambda^j=\mu$.
Its statistics are its statistics as a partial archive plus  $(0,N(\mu))$.
Write $\HH_\mu(\lambda)$ for the set of \emph{bounded} archives
at $\lambda$ whose first and second statistics lie in $[0,N(\mu')]$ and $[0,N(\mu)]$ respectively. 
\end{definition}

\begin{claim}\label{cl:archive}
We have signed matchings
\[
 \F_\mu(\lambda)\simeq\HH_\mu(\lambda),
 \qquad
 \F_{\mu'}(\lambda)\simeq\HH_\mu(\lambda),
\]
where the statistics of a filling $F$ are taken to be
$(\inv(F),\maj(F))$ and $(\maj(F),\inv(F))$, respectively.
\end{claim}

\begin{proof}
Write $\F$ for either $\F_\mu$ or $\F_{\mu'}$.
We construct signed matchings
\[
\F(\lambda)
=\HH_\mu^0(\lambda)
\simeq\HH_\mu^1(\lambda)
\simeq\HH_\mu^2(\lambda)
\simeq\cdots
\]
where $\HH_\mu^j(\lambda)$ consists of
(1) all complete bounded archives at $\lambda$ of length less
than $j$, along with (2) all pairs \((P,F)\) where \(P\) is a partial archive at \(\lambda\) of length \(j\) ending at \(\lambda^j\) and \(F\in\mathcal F(\lambda^j)\), and where its first and second statistics (the sum of those of \(P\) and \(F\)) must lie in $[0,N(\mu')]$ and $[0,N(\mu)]$ respectively. The sign of a pair is that of $P$. Below, signed matchings are restricted to the statistic intervals $[0,N(\mu')]$ and $[0,N(\mu)]$

To construct a signed  matching $\HH_\mu^j(\lambda)
\simeq\HH_\mu^{j+1}(\lambda)$ apply the identity on (1).
For (2) fix $P$.  Then for each pair $(P,F)$ identify this pair with  $(P,r_{\rm id},F)$ where $r_{\rm id}$ is the identity record at $\lambda^j$.
Then apply the appropriate  signed matching from Claims~\ref{cl:local-away}--\ref{cl:local-target} at $\lambda^j$  to the set of pairs $(r_{\rm id},F)$ (with all the terms indexed by non-identity records moved to the right hand side).  Then for each record  this produces we form a sequence of records $P'$ by appending that record to $P$ and use fillings associated to this record to form a set of pairs $(P',F)$ in $\HH_\mu^{j+1}(\lambda)$.  If Claim \ref{cl:local-target} was applied we also get a completed archive of length $j$.

Finally, note that all partial archives eventually vanish as their length increases.  Indeed, the value of the second statistic minus the first on any  filling in a partial archive can be at most $N(\mu)$ minus the sum of the costs of its records but at least $-N(\mu')$. However, the cost of an arbitrarily long sequence of records cannot be bounded: a subsequence of cost $0$ records must have (uniformly) bounded length since the successive outputs increase in dominance order, whence there must be infinitely many positive cost records in such a sequence.
\end{proof}

\begin{proof}[Proof of Theorem~\ref{th:main}]
Fix  a partition $\mu$ and a content $\nu$ both of size $n$.
Let $X$ and $Y$ be the sets of fillings of content $\nu$
of shapes $\mu$ and $\mu'$, respectively, with statistics
$(\inv,\maj)$ and $(\maj,\inv)$, respectively.
Let $\mathcal L$ be the set of lists of notes of content
$\nu$ and length equal to the largest absolute value
occurring in $\nu$. By Claim~\ref{cl:lists} we have
\[
X\simeq\bigsqcup_{L\in\mathcal L}
\{L\}\times\F_\mu(\upsilon(L)),\qquad
Y\simeq\bigsqcup_{L\in\mathcal L}
\{L\}\times\F_{\mu'}(\upsilon(L)).
\]

Keeping $L$ fixed and applying Claim~\ref{cl:archive}
to each summand gives signed matchings from both sets to
\[
\bigsqcup_{L\in\mathcal L}
\{L\}\times\HH_\mu(\upsilon(L)).
\]
Composing these matchings gives $X\simeq Y$.
Since all fillings of content $\nu$ have the same sign,
this gives the required bijection.
\end{proof}

\section*{Acknowledgements}
The author used Codex to write Python scripts to check combinatorial
equalities in finite cases, to double-check certain mathematical
arguments before committing to developing them fully, and to help
with spelling, grammar, and \LaTeX{} formatting.


\begin{thebibliography}{9}
\bibitem{GM} A.~M. Garsia and S.~C. Milne,
\href{https://doi.org/10.1073/pnas.78.4.2026}{Method for constructing
bijections for classical partition identities}, \emph{Proc. Natl. Acad.
Sci. USA} \textbf{78} (1981), 2026--2028.
\bibitem{GV} I. Gessel and G. Viennot,
\href{https://doi.org/10.1016/0001-8708(85)90121-5}{Binomial determinants,
paths, and hook length formulae}, \emph{Adv. Math.} \textbf{58} (1985),
300--321.
\bibitem{HHL} J. Haglund, M. Haiman and N. Loehr,
\href{https://arxiv.org/abs/math/0409538}{A combinatorial formula for
Macdonald polynomials}, \emph{J. Amer. Math. Soc.} \textbf{18} (2005),
735--761.
\bibitem{HawkesDyck} G.~Hawkes,
\emph{A combinatorial proof of area and dinv symmetry on Dyck paths},
\href{https://arxiv.org/abs/2611.40274}{arXiv:2611.40274} (2026).
\bibitem{LoehrSymmetry} Nicholas Loehr,
An \emph{Outrageous} Bijective Proof of the $q,t$-Symmetry Property of
Macdonald Polynomials, preprint dated 12/9/2026.
\bibitem{Inoue} T.~Inoue,
\href{https://www.combinatorics.org/ojs/index.php/eljc/article/download/v33i1p9/pdf\#page=7}{New bijective proofs pertaining to alternating sign matrices},
\emph{Electron. J. Combin.} \textbf{33} (2026), no.~1, Paper~1.9.
\end{thebibliography}
\end{document}